\documentclass[a4paper,english]{article}
\usepackage[a4paper]{geometry}
\usepackage{amsthm,amsmath,amssymb,mathtools}
\usepackage{enumerate,enumitem,csquotes,verbatim}
\usepackage{setspace}
\usepackage[numbers]{natbib}
\usepackage{hyperref}
\usepackage{color}
\usepackage{tikz}

\theoremstyle{plain}
\newtheorem*{theorem*}{Theorem}
\newtheorem{theorem}{Theorem}
\newtheorem{lemma}[theorem]{Lemma}
\newtheorem{claim}[theorem]{Claim}

\newtheorem*{claim*}{Claim}

\theoremstyle{definition}

\theoremstyle{remark}

\let\emptyset\varnothing

\newcommand\ex{\ensuremath{\mathrm{ex}}}

\title{Counting disjoint stars in graphs without long paths or large matchings}

\author{Teeradej Kittipassorn\thanks{\,Department of Mathematics and Computer Science, Faculty of Science, Chulalongkorn University, Bangkok 10330, Thailand; \texttt{teeradej.k@chula.ac.th}} \thanks{\,Centre of Excellence in Mathematics, Ministry of Higher Education, Science, Research and Innovation, Thailand}
  \and Puttimet Tulabadee\thanks{\,Department of Mathematics and Computer Science, Faculty of Science, Chulalongkorn University, Bangkok 10330, Thailand; \texttt{6770092623@student.chula.ac.th}.}}

\begin{document}
\maketitle

\begin{abstract}
For graphs $H$ and $F$, the generalized Tur\'an number $\ex(n,H,F)$ is the largest
number of copies of $H$ in an $n$-vertex graph containing no copy of $F$. We study
$\ex(n,H,F)$ when $H=lS_a$ is the disjoint union of $l$ stars on $a$ vertices
each. When $F$ is the path $P_4$ on four vertices, $a\geq 4$ and $l\leq
2^{a-1}-1$, and when $F=P_5$, $a\geq 5$ and $l\in\{2,3\}$, we show that $l$
vertex-disjoint stars of almost equal orders form an extremal graph, and for $P_4$
it is the unique one. For $P_6$ and $l=2$ the picture changes, and when $a\geq 6$
the complete bipartite graph $K_{2,n-2}$ is extremal. Finally, we determine $
\ex(n,lS_a,M_{l+1})$ for every $n$, where $M_{l+1}$ is a matching with $l+1$
edges, extending a result of Gerbner that holds for large $n$. Our proofs compare
the copies before and after merging two components by explicit injections.
\end{abstract}

\section{Introduction}
Extremal graph theory is one of the most studied areas in combinatorics. A part of this field is a study of \emph{the Tur\'an problem}, which seeks to determine $\ex(n,F)$ exactly, the largest number of edges in an $F$-free graph on $n$ vertices, or seeks to determine bounds on $\ex(n, F)$, or seeks to determine the asymptotic behaviour of $\ex(n, F)$ for large enough $n$. The Tur\'an problem was initiated by Tur\'an~\cite{MR18405}, in 1941. 

A natural generalization is to study $\ex(n, H, F)$, the largest number of copies of $H$ in an $F$-free graph on $n$ vertices. This problem, most commonly referred to as \emph{the generalized Tur\'an problem}, was initiated in 2016 by Alon and Shikhelman~\cite{MR3548290}, who studied some cases where $H$ is a complete graph or a tree and $F$ is a cycle, a tree or a complete bipartite graph. There have been many studies of the generalized Tur\'an problem. Gerbner~\cite{MR4535713} collected and examined some cases where $H$ or $F$ is a small graph with at most four vertices and  this paper contains the case where $H$ is a star and $F$ is a path. Gy\H{o}ri, Wang, and Woolfson~\cite{MR4578297}, and Gerbner~\cite{MR4557787}  studied the case where $H$ or $F$ is a double star $S_{a,b}$ which consists of a central edge $uv$, $a$ leaves connected to $u$ and $b$ leaves connected to $v$. Gerbner~\cite{Gerbner2024} studied the case where $H$ or $F$ is a matching.

Not much attention has been paid to the case where $H$ or $F$ is multiple disjoint graphs. Some such research includes the case where $F$ is disjoint copies of a complete graph, a cycle, or a complete bipartite graph in~\cite{MR4728571}, \cite{MR3996750}, \cite{MR4452851}, and the case where $F$ is disjoint paths in~\cite{MR4430071}, \cite{Huang}.

Let $lS_a$ denote the disjoint union of $l$ stars on $a$ vertices each. When
$l=1$, Gy\H{o}ri, Salia, Tompkins and Zamora~\cite{Gyori} determined $
\ex(n,S_a,P_k)$ for sufficiently large $n$, Gerbner~\cite{MR4535713}
discussed the case where $F=P_4$, and a result of Liu and Zhang~\cite{Liu}
on complete multipartite graphs covers the case where $F$ is a matching.
When $a=2$, the graph $lS_a$ is a matching, and this case was studied by
Gerbner~\cite{MR4535713,Gerbner2024}. Letzter~\cite{Letzter} determined the order of magnitude of $\ex(n,H,F)$ for every
graph $H$ and every tree $F$. To the best of our knowledge, no exact results are
known for the case where $H=lS_a$ with $l\geq 2$ and $a\geq 3$ and $F$ is a path.

In this paper, let $\mathcal{N}(H,G)$ denote the set of all copies of $H$ in $G$ and $N(H,G)$ denote the number of copies of $H$ in $G$.  We study the generalized Tur\'an number $\ex(n,H,F)=\max\{N(H,G): G$ is an
$F$-free graph on $n$ vertices$\}$. Let $S_a$ denote a star on $a$ vertices and let $S_{l}(n)$ be a star forest on $n$ vertices with $l$ components such that the numbers of vertices of the components
are as equal as possible. That is $S_{l}(n)$ consists of $l-r$ components of $S_b$ and $r$ components of $S_{b+1}$ where $n=bl+r$. 

The first result determines $\ex(n, H, F)$ where $H$ is the disjoint union of stars of equal size and $F$ is the path $P_4$ on four vertices.
Every component of $S_l(n)$ is a star, so $S_l(n)$ contains no $P_4$, and each
copy of $lS_a$ in $S_l(n)$ uses each component exactly once.
\begin{theorem} \label{thm:lSaP4}
For $a\geq4$ and $1 \leq l \leq 2^{a-1}-1$, $\ex(n, lS_{a}, P_{4})=N(lS_{a},S_{l}(n))$. Moreover, $S_{l}(n)$ is the unique extremal graph for $n\geq al$.
\end{theorem}
Roughly speaking, since $l\leq 2^{a-1}-1$, merging the two smallest stars of a
star forest with more than $l$ components increases the number of copies of
$lS_a$, so an extremal graph has exactly $l$ components. The number of copies is
then a product of $l$ binomial coefficients, which is largest when the stars have
orders as equal as possible.
The second result deals with the case where $H$ is the disjoint union of two or three stars of fixed size and $F$ is the path $P_5$ on five vertices.
\begin{theorem} \label{thm:lSaP5}
For $a\geq5$ and $l=2$ or $3$, $\ex(n, lS_{a}, P_{5})=N(lS_{a}, S_{l}(n))$.
\end{theorem}
The condition $a\geq 5$ cannot be dropped, as we discuss in
Section~\ref{sec:conclude}.
Third, we consider the case where $H$ is the disjoint union of two stars of equal size and $F$ is the path $P_6$ on six vertices.
\begin{theorem} \label{thm:2SaP6}
For $a\geq6$, $\ex(n, 2S_{a}, P_{6})=N(2S_{a},K_{2,n-2})$. 
\end{theorem}
Since $K_{2,n-2}$ has $P_5$, this graph  cannot be used in
Theorem~\ref{thm:lSaP5}. On the other hand this graph has no $P_6$ and has more copies of $2S_a$ than $S_2(n)$.
The last result deals with the case where $H$ is the disjoint union of $l$ stars of fixed size and $F$ is a matching $M_{l+1}$ with $l+1$ edges.  
\begin{theorem} \label{thm:lSaMl}
For $a\geq4$, $\ex(n, lS_{a}, M_{l+1})=N(lS_{a},K_{l,n-l})$.
\end{theorem}
Since the extremal graph is an $M_{l+1}$-free graph, the set of centers of any $lS_a$ is unique.

Gerbner~\cite{Gerbner2024} showed that $\ex(n,H,M_s)=N(H,H(n,2s-1,s-1))$ for every
graph $H$ whose vertex cover number $\tau(H)$ is at most $s-1$, provided $n$ is
sufficiently large, where $H(n,2s-1,s-1)$ is the graph obtained from
$K_{s-1,n-s+1}$ by adding all edges inside the part of order $s-1$. For $H=lS_a$ with $l\geq 2$,
Theorem~\ref{thm:lSaMl} removes the condition on $n$ and determines $
\ex(n,lS_a,M_{l+1})$ exactly for every $n$.

The rest of this paper is organized as follows. Section 2 is devoted to the proof of Theorem~\ref{thm:lSaP4}. In Section 3, we prove Theorem~\ref{thm:lSaP5}. We prove Theorems~\ref{thm:2SaP6} and \ref{thm:lSaMl} in Sections 4 and 5, respectively. Finally, we conclude the paper in Section~\ref{sec:conclude} with some open problems.
\section{Proof of Theorem~\ref{thm:lSaP4}}
\label{sec:thm:sat}
First we introduce and prove a lemma that we will use throughout the paper.
\begin{lemma}\label{lem:1}
If $x\geq b\geq 1$ and $x+1<y$, then $\binom{x}{b}\binom{y}{b}<\binom{x+1}{b}
\binom{y-1}{b}$.
\end{lemma}
\begin{proof} The inequality $\binom{x}{b}\binom{y}{b}<\binom{x+1}{b}\binom{y-1}{b}$ can be reduced to $(x-b+1)y<(x+1)(y-b)$, which is equivalent to $x+1<y$.
\end{proof}
The following claim tells us what a $P_4$-free graph looks like.
\begin{claim}\label{claim:1}
If $G$ is a $P_{4}$-free graph, then each component of $G$ is either $K_3$ or $S_r$ for some $r\geq1$.    
\end{claim}
\begin{proof}[Proof]
Let $C$ be a component of $G$. We divide the proof into two cases, according to the existence of a vertex of degree more than two. Note that $C$ cannot have more than one vertex of degree more than two, otherwise $C$ would have $P_4$ as a subgraph. 

\textbf{Case 1.} Component $C$ has no vertex of degree more than two. In this case, $C$ is a path or a cycle. Since there is no $P_4$, $C$ is either $P_1$, $P_2$, $P_3$ or $C_3$, that is $S_1$, $S_2$, $S_3$ or $K_3$.

\textbf{Case 2.} Component $C$ has a vertex $u$ of degree more than two.  Let $v$ be a
neighbor of $u$. If the degree of $v$ is more than one, then $C$ has $P_4$ as a subgraph. Hence $C$ has one vertex of degree more than two and the other vertices have degree one. That is $C$ is an $S_r$ for some $r\geq4$. 
\end{proof}
\begin{proof}[Proof of Theorem~\ref{thm:lSaP4}] We take an extremal graph $G$ and modify it, without decreasing the number of
copies of $lS_a$, until it becomes $S_l(n)$. Clearly, if $n<al$, then $\ex(n, lS_{a}, P_{4})=0=N(lS_{a},S_{l}(n))$. So we let $n\geq al$ and let $G$ be a $P_4$-free graph on $n$ vertices such that $\ex(n, lS_{a}, P_{4})=N(lS_{a},G)$. Note that $\ex(n, lS_{a}, P_{4})>0$. By Claim~\ref{claim:1}, each component of $G$ is either $K_3$ or $S_r$ for some $r\geq1$. Every component of $G$ contains a copy of $S_a$. Indeed, fix a copy $L$ of $lS_a$
in $G$ and a component $S_r$ of $G$ containing a star of $L$. If a component $D$
of $G$ contains no $S_a$, then deleting the edges of $D$ and joining the center of
$S_r$ to all vertices of $D$ gives a $P_4$-free graph on $n$ vertices containing
every copy of $lS_a$ in $G$ and also the copy obtained from $L$ by replacing a
leaf in $S_r$ by a vertex of $D$, a contradiction. Hence, by the claim, every
component of $G$ is a star with at least $a$ vertices. 

Next, we will show that $G$ has $l$ components. The following lemma tells us that a star forest with $m$ components where $m>l$ can be modified to a star forest with $m-1$ components containing more copies of $lS_a$.
\begin{lemma}\label{lem:2}
Let $1\leq l\leq 2^{a-1}-1$ and $m>l$. Let $A=S_{a_{1}}\cup S_{a_{2}}\cup\dots\cup
S_{a_{m}}$ be a star forest where $a_1\geq a_2\geq\dots\geq a_m\geq a$, and let
$B=S_{a_{1}}\cup\dots\cup S_{a_{m-2}}\cup S_{a_{m-1}+a_{m}}$. Then
$N(lS_a,A)<N(lS_a,B)$.
\end{lemma}
\begin{proof}
Let $A=A_1 \cup A_2$ and $B=B_1 \cup B_2$ where $A_{1}=B_{1}=S_{a_{1}} \cup S_{a_{2}} \cup \dots \cup S_{a_{m-2}}$, $A_{2}=S_{a_{m-1}} \cup S_{a_{m}}$, and $B_{2}=S_{a_{m-1}+a_{m}}$. Let $A^\prime_{k}=S_{a_{1}} \cup S_{a_{2}} \cup \dots \cup S_{a_{m-k}}$ where $2 \leq k \leq l+1$ and $A^{\prime\prime}_{k}=S_{a_{m-k+1}} \cup S_{a_{m-k+2}} \cup \dots \cup S_{a_{m}}$ where $2 \leq k \leq l$. Then, by considering the last component of $A$ not intersecting a given $lS_a$, we observe that
\begin{align*}
\mathcal{N}(lS_{a},A) &= \mathcal{N}(lS_{a}, S_{a_{1}} \cup S_{a_{2}} \cup \dots \cup S_{a_{m}}) \\ &=\mathcal{N}(lS_{a}, A_1) \cup \mathcal{N}((l-1)S_{a}, A_1)\times\mathcal{N}(S_{a}, A_2) \\ & \cup \mathcal{N}((l-2)S_{a}, A^\prime_{3})\times\mathcal{N}(2S_{a}, A^{\prime\prime}_2) \\ & \cup \dots \cup \mathcal{N}((l-k)S_{a}, A^\prime_{k+1})\times\mathcal{N}(kS_a,A^{\prime\prime}_{k})\\ & \cup \dots \cup \mathcal{N}(lS_a,A^{\prime\prime}_{l})
\end{align*} 
and
\begin{align*}
\mathcal{N}(lS_{a},B) &= \mathcal{N}(lS_{a}, S_{a_{1}} \cup S_{a_{2}} \cup \dots \cup S_{a_{m-2}} \cup S_{a_{m-1}+a_{m}}) \\&=\mathcal{N}(lS_{a}, B_1) \cup \mathcal{N}((l-1)S_{a}, B_1)\times\mathcal{N}(S_{a}, B_2). 
\end{align*}
We denote the star $S_a$ whose edges are $e_{1},e_{2},\dots,e_{a-1}$  by $S_{a}(e_{1},e_{2},\dots,e_{a-1})$. Let $e_1, e_2, \dots, e_{a_{m-1}-1}$ and $f_1, f_2, \dots, f_{a_{m}-1}$ be the edges of $S_{a_{m-1}}$ and $S_{a_{m}}$ in $A_2$ respectively. Let $e^\prime_1, e^\prime_2, \dots, e^\prime_{a_{m-1}-1},$ $ f^\prime_1, f^\prime_2, \dots, f^\prime_{a_{m}-1}, g^\prime$ be the edges of $S_{a_{m-1}+a_{m}}$ in $B_2$. There is a natural bijection $\phi_1$ between $\mathcal{N}(S_{a}, A_1)$ and $\mathcal{N}(S_{a}, B_1)$. There is also a natural injection $\phi_2$ from $\mathcal{N}(S_{a}, A_2)$ to $\mathcal{N}(S_{a}, B_2)$ which sends $S_{a}(e_{i_{1}}, e_{i_{2}}, \dots, e_{i_{a-1}})$ to $S_{a}(e^\prime_{i_{1}}, e^\prime_{i_{2}}, \dots, e^\prime_{i_{a-1}})$ and sends $S_{a}(f_{i_{1}}, f_{i_{2}}, \dots, f_{i_{a-1}})$ to $S_{a}(f^\prime_{i_{1}}, f^\prime_{i_{2}}, \dots, f^\prime_{i_{a-1}})$. 

Next, for $1 \leq z \leq a-2$ and $1\leq k_1<k_2<\dots<k_{z-1}<k_{z} \leq a-1$, we define a \emph{reflecting edges $k_1,k_2, \dots,k_{z}$ injection} $\phi^{(z)}_{k_1,k_2, \dots,k_{z}} \colon \mathcal{N}(S_{a}, S_{a}(f_1, f_2, \dots, f_{a_{m}-1}))\rightarrow\mathcal{N}(S_{a}, B_2)$ by sending $$S_{a}(f_{i_{1}}, \dots, f_{i_{k_1-1}}, f_{i_{k_1}}, f_{i_{k_1+1}}, \dots, f_{i_{k_2-1}}, f_{i_{k_2}}, f_{i_{k_2+1}}, \dots, f_{i_{k_{z}-1}}, f_{i_{k_{z}}}, f_{i_{k_{z}+1}}, \dots, f_{i_{a-1}})$$ where $i_{1}< i_{2}<\dots <i_{a-1} \in \{1, 2,\dots, a_{m}-1\}$ to $$S_{a}(f^\prime_{i_{1}}, \dots, f^\prime_{i_{k_1-1}}, e^\prime_{i_{k_1}}, f^\prime_{i_{k_1+1}}, \dots, f^\prime_{i_{k_2-1}}, e^\prime_{i_{k_2}}, f^\prime_{i_{k_2+1}}, \dots, f^\prime_{i_{k_{z}-1}}, e^\prime_{i_{k_{z}}}, f^\prime_{i_{k_{z}+1}}, \dots, f^\prime_{i_{a-1}}).$$

We enumerate $\phi^{(1)}_{1}, \dots,\phi^{(1)}_{a-1}, \phi^{(2)}_{1,2}, \dots, \phi^{(2)}_{a-2,a-1}, \dots, \phi^{(a-2)}_{1,2,\dots,a-2},\dots, \phi^{(a-2)}_{2,3,\dots,a-1}$ as $\phi^{*}_3,\phi^{*}_4,\dots,\phi^{*}_{2^{a-1}}$.
Lastly, we define a \emph{predecessor injection} $\phi_{P} \colon \mathcal{N}(S_{a}, S_{a_{2}} \cup \dots \cup S_{a_{m-1}})\rightarrow\mathcal{N}(S_{a}, B_1)$ by sending $S_a$ in $S_{a_{p}}$ of $A$ to $S_a$ in $S_{a_{p-1}}$ of $B$ naturally, that is sending $S_{a}(h_{i_{1}}, h_{i_{2}}, \dots, h_{i_{a-1}})$ where $h_{1}, h_{2}, \dots, h_{a_{p}-1}$ are the edges of $S_{a_{p}}$ in $A$ to $S_{a}(h^\prime_{i_{1}}, h^\prime_{i_{2}}, \dots, h^\prime_{i_{a-1}})$ where $h^\prime_{1}, h^\prime_{2}, \dots, h^\prime_{a_{p-1}-1}$ are the edges of $S_{a_{p-1}}$ in $B_1$. Note that we can do this because $a_{p-1}\geq a_{p}$.

Now we construct an injection from $\mathcal{N}(lS_{a}, A)$ to $\mathcal{N}(lS_{a}, B)$. In step 1, we use $\phi_1$ to match elements in $\mathcal{N}(lS_{a}, A_1)$ to those in $\mathcal{N}(lS_{a}, B_1)$. In step 2, we inject $\mathcal{N}((l-1)S_{a}, A_1)\times\mathcal{N}(S_{a}, A_2)$ to $\mathcal{N}((l-1)S_{a}, B_1)\times\mathcal{N}(S_{a}, B_2)$ by $\underbrace{\phi_1\times\phi_1\times\dots\times\phi_1}_{\text{$l-1\;$times}}\times\phi_2$. In step 3, we inject $\mathcal{N}((l-2)S_{a}, A^\prime_{3})\times\mathcal{N}(2S_{a}, A_2)$ to $\mathcal{N}((l-1)S_{a}, B_1)\times\mathcal{N}(S_{a}, B_2)$ by sending the first part that is $(l-2)S_a$ by $\underbrace{\phi_1\times\phi_1\times\dots\times\phi_1}_{\text{$l-2\;$times}}$, sending the second last $S_a$ by $\phi_{P}$, and sending the last $S_a$ by $\phi^{*}_3$. In step $k+1$, for $3\leq k\leq l$, we inject $\mathcal{N}((l-k)S_{a},
A^\prime_{k+1})\times\mathcal{N}(kS_{a},A^{\prime\prime}_{k})$ to $\mathcal{N}
((l-1)S_{a}, B_1)\times\mathcal{N}(S_{a}, B_2)$ by sending the first part that is
$(l-k)S_a$ by $\underbrace{\phi_1\times\phi_1\times\dots\times\phi_1}
_{\text{$l-k\;$times}}$, sending the second part which is not from $S_{a_{m}}$ by
$\underbrace{\phi_{P}\times\phi_{P}\times\dots\times\phi_{P}}_{\text{$k-1\;
$times}}$, and sending the last $S_a$ from $S_{a_{m}}$ by $\phi^{*}_{k+1}$. If $l=1$, only steps 1 and 2 occur.

The image of the injections in step 2 is disjoint from those in the other steps since each star in the image of $\phi_2$ consists of edges entirely from either ${e^\prime_1, e^\prime_2, \dots, e^\prime_{a_{m-1}-1}}$ or ${f^\prime_1, f^\prime_2, \dots, f^\prime_{a_{m}-1}}$, while each star in the image of $\phi^{*}_k$ contains edges of both types. Moreover, every two injections in step 3 onwards have disjoint images because the injections $\phi^{*}_k$ reflect distinct sets of edges. We divide $\mathcal{N}(lS_a,A)$ into $l+1$ parts that need $l-1$ different $\phi^{*}_k$. Since we have $2^{a-1}-2$ types of $\phi^{*}_k$, if $2\leq l \leq 2^{a-1}-1$, we will have enough $\phi^{*}_{k}$ to make sure that they have different images in each step. This injection is not surjective. Indeed, since $m-2\geq l-1$ and every component
of $B$ has at least $a$ vertices, $B$ contains a copy of $lS_a$ whose last star
contains $g'$, and this copy is not in the image. Hence we get $N(lS_{a},A)=|\mathcal{N}(lS_{a},A)|<|\mathcal{N}(lS_{a},B)|=N(lS_{a},B)$. 
\end{proof}
Suppose that the number of components of $G$ is more than $l$. By Lemma~\ref{lem:2}, we can combine the last two stars in $G$ as one star. Then we get a new graph $H$ such that $N(lS_{a},H)>N(lS_{a},G)=\ex(n, lS_{a}, P_{4})$, a contradiction. Because $\ex(n, lS_{a}, P_{4})>0$, we need at least $l$ components. Hence, the number of components of $G$ is $l$. 

Next, we will show that the extremal graph is the case when  the components have orders as equal as possible. Suppose not. Without loss of generality, the components of $G$ are $S_{x_{1}}, S_{x_{2}}, \dots, S_{x_{l}}$, where $x_{1}+1<x_{2}$. By Lemma~\ref{lem:1}, we can move a leaf in $S_{x_{2}}$ to $S_{x_{1}}$ to increase the number of $lS_a$ from $\binom{x_{1}-1}{a-1}\binom{x_{2}-1}{a-1}\dots\binom{x_{l}-1}{a-1}$ to $\binom{x_{1}}{a-1}\binom{x_{2}-2}{a-1}\dots\binom{x_{l}-1}{a-1}$. That is a contradiction to $N(lS_{a},G)=\ex(n, lS_{a}, P_{4})$. Hence the components have orders
as equal as possible, that is $G=S_{l}(n)$.
\end{proof}
\section{Proof of Theorem~\ref{thm:lSaP5}}
Let $G\pm e$ be the graph obtained from $G$ by adding/removing an edge and let $S_{a,b}$ denote the graph obtained from a star with $a$ edges and a star with $b$ edges via joining the centers of
those two stars. Note that $S_{a,b}$ gives the number of leaves, while $S_a$ gives the number of vertices. The following claim tells us what a $P_5$-free graph looks like. 
\begin{claim}\label{claim:2}
If $G$ is a $P_5$-free graph, then each component of $G$ is either $K_3$, $K_4$, $P_4$, $C_4$, $K_4-e$, $S_{d}+e$ for some $d\geq4$, $S_r$ for some $r\geq1$, or $S_{p,q}$ where $p\geq2$, and $q\geq1$.   
\end{claim} 
\begin{proof}[Proof]
Let $C$ be a component of $G$. We divide the proof into two cases, according to the existence of a vertex of degree at least three.

\textbf{Case 1.} Component $C$ has no vertex of degree at least three. In this case, $C$ is a path or a cycle. Since there is no $P_5$, $C$ is either $P_1$, $P_2$, $P_3$, $P_4$, $C_3$ or $C_4$, that is $S_1$, $S_2$, $S_3$, $P_4$, $K_3$, or $C_4$.

\textbf{Case 2.} Component $C$ has a vertex $u$ of degree at least three. 

\textbf{Case 2.1.} Component $C$ has four vertices. In this case, $C$ is either $S_4$, $S_{4}+e$, $K_4-e$, or $K_4$. 

\textbf{Case 2.2.} Component $C$ has more than four vertices. If $u$ is adjacent to all other vertices, then there is at most one edge between the neighbors of $u$, otherwise $C$ would have $P_5$ as a subgraph and so $C=S_r$ for some $r\geq5$ or $C=S_d+e$ for some $d\geq5$. Suppose there is a vertex that is not adjacent to $u$. Since $C$ is connected, there is a nonneighbor of $u$ which is adjacent to a neighbor $v$ of $u$. Then $C$ contains $D=S_{2,1}$ as an induced subgraph, otherwise $C$ would have $P_5$ as a subgraph. 
Next, we will show that $C$ must be $S_{p,q}$ where $p\geq2$ and $q\geq1$. Since $C$ is $P_5$-free, $u$ and $v$ are the only vertices of $D$ which can be adjacent to vertices outside $D$. 
Suppose that $v$ has degree two. Then $u$ is the only
vertex of $D$ which can be adjacent to vertices outside $D$. Since $C$ is connected and $P_5$-free, there is no edge between vertices outside $D$. So the vertices outside $D$ must be adjacent to only $u$ and have degree one. Hence $C$ must be $S_{p,1}$ where $p\geq2$. Suppose that $v$ has degree more than two. Since $C$ is $P_5$-free, $C$ contains $F=S_{2,2}$ as an induced subgraph. As before, there is no edge between vertices outside $F$, and so they can only be adjacent to $u$ or $v$. If they were adjacent to both $u$ and $v$, there would be a $P_5$. Hence $C$ must be $S_{p,q}$ where $p\geq2$ and $q\geq2$.
\end{proof}
\subsection{Theorem 2 for $l=2$}
\begin{proof}[Proof of Theorem~\ref{thm:lSaP5} for $l=2$] We take an extremal graph $G$ and modify it, without decreasing the number of
copies of $2S_a$, until it becomes $S_2(n)$. Clearly, if $n<2a$, then $\ex(n, 2S_{a}, P_{5})=0=N(2S_{a},S_{2}(n))$. So we let $n\geq 2a$ and let $G$ be a $P_5$-free graph on $n$ vertices such that $N(2S_{a},G)=\ex(n, 2S_{a}, P_{5})$. Note that $\ex(n, 2S_{a}, P_{5})>0$. By
Claim~\ref{claim:2}, each component of $G$ is either $K_3$, $K_4$, $P_4$, $C_4$, $K_4-e$, $S_d+e$ for some $d\geq4$, $S_r$ for some $r\geq1$, or $S_{p,q},$ for some $p\geq2, q\geq1$. Without loss of generality, for $a\geq 5$, we may assume that each component of $G$ is not $S_1, S_2, \dots, S_{a-1}, K_3, K_4, P_4, C_4, K_4-e, S_4+e,\dots,S_{a-1}+e,$ or $S_{p,q}$ for $\max\{p,q\} \leq a-3$ since those components cannot contribute to the number of $S_{a}$. We may also assume that no component of $G$ is $S_{p,q}$ with $\min\{p,q\}
\leq a-2$, since replacing each such component by a star with the same
number of vertices does not decrease the number of copies of $S_a$. Indeed, since $S_{p,q}$ is $2S_a$-free and its smaller star contributes at most one $S_a$, moving each leaf of the smaller star to the bigger star increases the number of copies of $S_a$. Moreover, we may assume that each component of $G$ is not $S_{d}+e$ for any $d\geq a$ since replacing each of those components by $S_{d}$ preserves the number of $S_a$ in this component. Hence each component of $G$ is either $S_r (r\geq a\geq 5)$ or $S_{p,q} (p,q\geq a-1\geq4)$. 

We can modify any graph $A$ without decreasing the number of copies of $2S_a$ by the following two methods.

1. If $A$ has two stars as components, we can combine them by joining their centers.

2. If $A$ contains a double star $S_{p,q}$ as a component where $p \geq q$ and a vertex of degree at least $p$ in another component, we can replace the double star by a star with the same number of vertices. 

Clearly, the first method does not decrease the number of $2S_a$. The same holds for the second method by the following lemma.
\begin{lemma} \label{lem:3}
Let $A$ be a graph containing a double star $S_{p,q}$ as a component where $p \geq q \geq a-1$ and a vertex of degree at least $p$ in another component. Let $B$ be obtained from $A$ by replacing the double star $S_{p,q}$ by a star $S_{p+q+2}$. Then $N(2S_{a},A)<N(2S_{a},B)$.
\end{lemma} 
\begin{proof} Let $A=A_1 \cup A_2$ and $B=B_1 \cup B_2$ where $A_1=B_1, A_2= S_{p,q}$ and $B_2=S_{p+q+2}$. We observe that 
\begin{align*}
\mathcal{N}(2S_{a},A)&=\mathcal{N}(2S_{a},A_1 \cup A_2)\\&=\mathcal{N}(2S_{a},A_1) \cup \mathcal{N}(S_{a},A_1)\times\mathcal{N}(S_{a},A_2) \cup \mathcal{N}(2S_{a},A_2).     
\end{align*} 
and
\begin{align*}
\mathcal{N}(2S_{a},B)&=\mathcal{N}(2S_{a},B_1 \cup B_2)\\&=\mathcal{N}(2S_{a},B_1) \cup \mathcal{N}(S_{a},B_1)\times\mathcal{N}(S_{a},B_2).     
\end{align*}
We denote the star $S_a$ whose edges are $e_{1},e_{2},\dots,e_{a-1}$  by $S_{a}(e_{1},e_{2},\dots,e_{a-1})$. Let $e_1, e_2, \dots, e_p,$ $f_1, f_2, \dots, f_{q}, g$ be the edges of $A_2$ where $e_1, e_2, \dots, e_{p}$ are in the same star and $f_1, f_2, \dots, f_{q}$ are in the other star and $g$ is the central edge. Let $e^\prime_1, e^\prime_2, \dots, e^\prime_{p}, f^\prime_1, f^\prime_2, \dots, f^\prime_{q}, g^\prime$ be the edges of $B_2$. There is a natural bijection $\phi_1$ between $\mathcal{N}(S_{a}, A_1)$ and $\mathcal{N}(S_{a}, B_1)$. There is also a natural injection $\phi_2$ from $\mathcal{N}(S_{a}, A_2)$ to $\mathcal{N}(S_{a}, B_2)$ which sends $S_{a}(x_1, x_2, \dots, x_{a-1})$ to $S_{a}(x^\prime_{1},x^\prime_{2}, \dots, x^\prime_{a-1})$. Next, we define a \emph{reflecting the lowest edge injection} $$\phi_3 \colon \mathcal{N}(S_{a}, S_{a}(f_1, f_2, \dots, f_q))\rightarrow\mathcal{N}(S_{a}, B_2)$$ by sending $S_{a}(f_{i_{1}}, f_{i_{2}}, \dots, f_{i_{a-1}})$ where $i_{1}< i_{2}<\dots<i_{a-1} \in \{1, 2,\dots, q\}$ to $S_{a}(e^\prime_{i_{1}}, f^\prime_{i_{2}}, \dots, f^\prime_{i_{a-1}})$. Note that we can do this because $p\geq q$.

Now we construct an injection from $\mathcal{N}(2S_{a}, A)$ to $\mathcal{N}(2S_{a}, B)$. In step 1, we use $\phi_1$ to match elements in $\mathcal{N}(2S_{a}, A_1)$ to those in $\mathcal{N}(2S_{a}, B_1)$. In step 2, we inject $\mathcal{N}(S_{a}, A_1)\times\mathcal{N}(S_{a}, A_2)$ to $\mathcal{N}(S_{a}, B_1)\times\mathcal{N}(S_{a}, B_2)$ by $\phi_1\times\phi_2$. In step 3, since an element in $\mathcal{N}(2S_{a},A_2)$ cannot use an edge $g$, we inject $\mathcal{N}(2S_{a},A_2)$ to $\mathcal{N}(S_{a}, B_1)\times\mathcal{N}(S_{a}, B_2)$ by sending $S_{a}(e_{i_{1}}, e_{i_{2}}, \dots, e_{i_{a-1}})$ to $S_{a}(h^\prime_{i_{1}}, h^\prime_{i_{2}}, \dots, h^\prime_{i_{a-1}})$ where $h^\prime_{1}, h^\prime_{2}, \dots, h^\prime_{r}$ are the edges incident to the vertex of degree at least $p$ in $B_1$, and sending the other $S_a$ by $\phi_3$. The injections in steps 2 and 3 have disjoint images since each star in the image of $\phi_2$ consists of edges entirely from either $e^\prime_1, e^\prime_2, \dots, e^\prime_{p},g^\prime$ or $f^\prime_1, f^\prime_2, \dots, f^\prime_{q}, g^\prime$, while each star in the image of $\phi_3$ contains edges of both types. Observe that this injection is not surjective. For example, $S_a(h^\prime_{1}, h^\prime_{2}, \dots, h^\prime_{a-1}) \cup S_a(e^\prime_1, e^\prime_2, f^\prime_{3}, \dots, f^\prime_{a-1})$ is not mapped to (this $2S_a$ exists since $p,q,r \geq a-1$). Hence we get $N(2S_{a},A)=|\mathcal{N}(2S_{a},A)|<|\mathcal{N}(2S_{a}, B)|=N(2S_{a},B)$. 
\end{proof}

Recall that each component of our extremal graph $G$ is either $S_r (r\geq a \geq5)$ or $S_{p,q} (p,q\geq a-1 \geq4)$. We apply method 1 or 2 to $G$ to get another extremal graph repeatedly until it is not possible. We claim that the final extremal graph $G^\prime$ is either a double star or a union of a star $S_e$ and a double star $S_{f,g}$ where $f\geq g$ and $f>e-1$. Indeed, if $G^\prime$ has more than one star component, we can apply method 1. If $G^\prime$ has more than one double star component, we can apply method 2. So $G^\prime$ has at most one star component and at most one double star component. Note that $G^\prime$ cannot be a star since the number of $2S_{a}$ in a star is zero. If $G^\prime$ is a double star then we are done. Suppose $G^\prime$ is a union of a star $S_e$ and a double star $S_{f,g}$ where $f \geq g$. Then $f>e-1$ otherwise we can apply method 2.

For the second possibility of $G^\prime$, this case cannot occur, since we construct a $P_5$-free graph $G''$ on $n$
vertices with $N(2S_a,G'')>N(2S_a,G')$, which contradicts the extremality of
$G'$. Let $G^\prime=S_e \cup S_{f,g}$ where $f\geq g$ and $f>e-1$. Let $G^{\prime \prime}$ be obtained from $G^\prime$ by deleting the central edge of $S_{f,g}$ and joining the centers of $S_e$ and $S_{g+1}$. Note that $G^{\prime \prime}=S_{f+1} \cup S_{g,e-1}$. The difference between the number of copies of $2S_a$ in those two graphs is the difference of the number of copies of $2S_a$ that use the central edge of $S_{g,e-1}$ and those that use the central edge of $S_{f,g}$, that is $[\binom{g}{a-2}+\binom{e-1}{a-2}]\binom{f}{a-1}-[\binom{f}{a-2}+\binom{g}{a-2}]\binom{e-1}{a-1}$. We will show that this difference is positive.

It is sufficient to show that $\binom{e-1}{a-2}\binom{f}{a-1}>\binom{f}{a-2}\binom{e-1}{a-1}$ and $\binom{g}{a-2}\binom{f}{a-1}>\binom{g}{a-2}\binom{e-1}{a-1}$. Equivalently $(f-a+2)/(a-1)>(e-a+1)/(a-1)$ and $\binom{f}{a-1}>\binom{e-1}{a-1}$. Both inequalities can be reduced to $f>e-1$. Therefore $N(2S_{a}, G^\prime)<N(2S_{a},G^{\prime \prime})$. 

Hence we obtain an extremal graph in the form of a double star. Let $H$ be obtained from this double star by deleting the central edge. Observe that $H$ is also an extremal graph. Next, we will show that the components have orders
as equal as possible. Suppose that the components of $H$ are $S_x$ and $S_y$, where $x+1<y$. By Lemma~\ref{lem:1}, we can move a leaf in $S_y$ to $S_x$ to increase the number of $2S_a$ from $ \binom{x-1}{a-1}\binom{y-1}{a-1}$ to $ \binom{x}{a-1}\binom{y-2}{a-1}$. That is a contradiction to $N(2S_{a},H)=\ex(n, 2S_{a}, P_{5})$.  Hence the components of $H$ have orders as equal as possible, that is $N(2S_{a},S_2(n))=\ex(n, 2S_{a}, P_{5})$.            
\end{proof}
\subsection{Theorem 2 for $l=3$}
\begin{proof}[Proof of Theorem~\ref{thm:lSaP5} for $l=3$] We take an extremal graph $G$ and modify it, without decreasing the number of
copies of $3S_a$, until it becomes $S_3(n)$. Clearly if $n<3a$, then $\ex(n,3S_a, P_{5})=0=N(3S_{a},S_{3}(n))$. So we let $n\geq 3a$ and let $G$ be a $P_5$-free graph on $n$ vertices such that $N(3S_{a},G)=\ex(n, 3S_{a}, P_{5})$. Note that $\ex(n, 3S_{a}, P_{5})>0$. By Claim~\ref{claim:2}, each component of $G$ is either $K_3$, $K_4$, $P_4$, $C_4$, $K_4-e$, $S_d+e$ for some $d\geq4$, $S_r$ for some $r\geq1$, or $S_{p,q},$ for some $p\geq2, q\geq1$. By the same argument as Theorem 2 for $l=2$, we may assume that each component of $G$ is not $S_1, S_2, \dots, S_{a-1}, K_3, K_4, P_4, C_4, K_4-e, S_d+e$ where $d\geq4$ or $S_{p,q}$ where $\min\{p,q\} \leq a-2$. Hence each component of $G$ is either $S_r (r\geq a\geq 5)$ or $S_{p,q}(p,q\geq a-1\geq4)$. 

We can modify any graph $A$ without decreasing the number of copies of $3S_a$ by the following two methods.

1. If $A$ has two stars as components, we can combine them by joining their centers.

2. If $A$ contains a double star $S_{p,q}$ where $p \geq q$ as a component and two other components, each containing a vertex of degree at least $p$, we can replace the double star by a star with the same number of vertices. 

Clearly, the first method does not decrease the number of $3S_a$. The same holds for the second method by the following lemma.
\begin{lemma}\label{lem:4}
Let $A$ be a graph containing a double star $S_{p,q}$ as a component where $p \geq q\geq a-1$ and two other components, each containing a vertex of degree at least $p$. Let $B$ be obtained from $A$ by replacing the double star $S_{p,q}$ by a star $S_{p+q+2}$. Then $N(3S_{a},A)<N(3S_{a},B)$.
\end{lemma}
\begin{proof}
Let $A=A_1 \cup A_2$ and $B=B_1 \cup B_2$ where $A_1=B_1, A_2=S_{p,q}$ and $B_2=S_{p+q+2}$. Suppose that $v_1$ and $v_2$ are vertices of degree at least $p$ in different components of $A_1$. We observe that 
\begin{align*}
\mathcal{N}(3S_{a},A)&=\mathcal{N}(3S_{a},A_1 \cup A_2)\\&=\mathcal{N}(3S_{a},A_1) \cup \mathcal{N}(2S_{a},A_1)\times\mathcal{N}(S_{a},A_2) \cup \mathcal{N}(S_{a},A_1)\times\mathcal{N}(2S_{a},A_2)
\end{align*}
\begin{align*}
 \text{and} \indent \mathcal{N}(3S_{a},B)&=\mathcal{N}(3S_{a},B_1\cup B_2)\\&=\mathcal{N}(3S_{a},B_1) \cup \mathcal{N}(2S_{a},B_1)\times\mathcal{N}(S_{a},B_2).    
\end{align*}
Let $e_1, e_2, \dots, e_{p}, f_1, f_2, \dots, f_{q}, g$ be the edges of $A_2$ where $e_1, e_2, \dots, e_{p}$ are in the same star and $f_1, f_2, \dots, f_{q}$ are in the other star and $g$ is the central edge. Let $e^\prime_1, e^\prime_2, \dots, e^\prime_{p}, f^\prime_1, f^\prime_2, \dots, f^\prime_{q}, g^\prime$ be the edges of $B_2$. There is a natural bijection $\phi_1$ between $\mathcal{N}(S_{a}, A_1)$ and $\mathcal{N}(S_{a}, B_1)$. There is also a natural injection $\phi_2$ from $\mathcal{N}(S_{a}, S_{p,q})$ to $\mathcal{N}(S_{a}, S_{p+q+2})$ which sends $S_{a}(x_1, x_2, \dots, x_{a-1})$ to $S_{a}(x^\prime_{1},x^\prime_{2}, \dots, x^\prime_{a-1})$. Next, we define a \emph{reflecting the lowest edge injection} $$\phi_3 \colon \mathcal{N}(S_{a}, S_{a}(f_1, f_2, \dots, f_q))\rightarrow\mathcal{N}(S_{a}, S_{p+q+2})$$ by sending $S_{a}(f_{i_{1}}, f_{i_{2}}, \dots, f_{i_{a-1}})$ where $i_{1}< i_{2}< \dots < i_{a-1} \in \{1, 2,\dots, q\}$ to $S_{a}(e^\prime_{i_{1}}, f^\prime_{i_{2}}, \dots, f^\prime_{i_{a-1}})$. Next, we define a \emph{reflecting the second lowest edge injection} $$\phi_4 \colon \mathcal{N}(S_{a}, S_{a}(f_1, f_2, \dots, f_q))\rightarrow\mathcal{N}(S_{a}, S_{p+q+2})$$ by sending $S_{a}(f_{i_{1}}, f_{i_{2}}, \dots, f_{i_{a-1}})$ where $i_{1}< i_{2}< \dots < i_{a-1} \in \{1, 2,\dots, q\}$ to $S_{a}(f^\prime_{i_{1}}, e^\prime_{i_{2}}, \dots, f^\prime_{i_{a-1}})$.

Now we construct an injection from $\mathcal{N}(3S_{a}, A)$ to $\mathcal{N}(3S_{a}, B)$. First, we use $\phi_1$ to match elements in $\mathcal{N}(3S_{a}, A_1)$ to those in $\mathcal{N}(3S_{a}, B_1)$. Second, we inject $\mathcal{N}(2S_{a}, A_1)\times\mathcal{N}(S_{a}, A_2)$ to $\mathcal{N}(2S_{a}, B_1)\times\mathcal{N}(S_{a}, B_2)$ by $\phi_1\times\phi_2$. Third, we inject $\mathcal{N}(S_{a}, A_1)\times\mathcal{N}(2S_{a},A_2)$ to $\mathcal{N}(2S_{a}, B_1)\times\mathcal{N}(S_{a},B_2)$. If the first $S_a$ does not use the component that contains $v_2$, we do this by
sending the first $S_a$ by $\phi_1$, sending the second $S_a$ by $S_{a}(e_{i_{1}}, e_{i_{2}}, \dots, e_{i_{a-1}})$ to $S_{a}(h^\prime_{i_{1}}, h^\prime_{i_{2}}, \dots, h^\prime_{i_{a-1}})$ where $h^\prime_{1}, h^\prime_{2}, \dots, h^\prime_{r_1}$ are the edges incident to $v_2$ in $B_1$, and sending the other $S_a$ by $\phi_3$. If it uses
the component that contains $v_2$, we do this by sending the first $S_a$ by $\phi_1$, sending the second $S_a$ by $S_{a}(e_{i_{1}}, e_{i_{2}}, \dots, e_{i_{a-1}})$ to $S_{a}(t^\prime_{i_{1}}, t^\prime_{i_{2}}, \dots, t^\prime_{i_{a-1}})$ where $t^\prime_{1}, t^\prime_{2}, \dots, t^\prime_{r_2}$ are the edges incident to $v_1$ in $B_1$, and sending the other $S_a$ by $\phi_4$. 

The injections in the second and third steps have disjoint images, since each star in the image of $\phi_2$ consists of edges entirely from $e^\prime_1, e^\prime_2, \dots, e^\prime_p, g^\prime$ or $f^\prime_1, f^\prime_2, \dots, f^\prime_q, g^\prime$, while each star in the images of $\phi_3$ and $\phi_4$ contains edges of both types $e$ and $f$. Moreover, injections in the two cases of the third step have disjoint images because $\phi_3$ and $\phi_4$ reflect edges on distinct indices. Observe that this injection is not surjective. For example, $S_a(t^\prime_{1}, t^\prime_{2}, \dots, t^\prime_{a-1}) \cup S_a(h^\prime_{1}, h^\prime_{2}, \dots, h^\prime_{a-1}) \cup S_a(e^\prime_1, e^\prime_2, f^\prime_{3}, \dots, f^\prime_{a-1})$ is not mapped to. Hence we get $N(3S_{a},A)=|\mathcal{N}(3S_{a},A)|<|\mathcal{N}(3S_{a}, B)|=N(3S_{a},B)$.
\end{proof}
Recall that each component of $G$ is either $S_r (r\geq a \geq5)$ or $S_{p,q} (p,q\geq a-1 \geq 4)$. We apply method 1 or 2 to $G$ to get an extremal graph repeatedly until it is not possible. We claim that the final extremal graph $G^\prime$ is either

1. a union of a star and a double star,

2. a union of two double stars, or

3. a union of a star $S_e$ and two double stars $S_{f_1,g_1}$ and $S_{f_2,g_2}$ where $f_1\geq g_1, f_2\geq g_2$ and $\min\{f_1, f_2\}>e-1$. 

Indeed, if $G^\prime$ has more than one star component, we can apply method 1. If $G^\prime$ has more than two double star components, we can apply method 2. So $G^\prime$ has at most one star component and at most two double star components. Note that $G^\prime$ cannot be a star or a double star, since the number of $3S_{a}$ in a star or a double star is zero. If $G^\prime$ is a union of a star and a double star or a union of two double stars then we are done. Suppose $G^\prime$ is a union of a star $S_e$ and two double stars $S_{f_1,g_1}$ and $S_{f_2,g_2}$ where $f_1\geq g_1$ and $f_2\geq g_2$. Then $\min\{f_1,f_2\}>e-1$ otherwise we can apply method 2. Indeed, if $\min\{f_1,f_2\}\leq e-1$, let $f_i=\min\{f_1,f_2\}$ and $j\neq i$.
Then the center of $S_e$ has degree $e-1\geq f_i$ and $S_{f_j,g_j}$ has a vertex
of degree $f_j+1>f_i$, so method 2 applies to $S_{f_i,g_i}$.

The third possibility cannot occur, since we construct a $P_5$-free graph $G''$ on $n$
vertices with $N(3S_a,G'')>N(3S_a,G')$, which contradicts the extremality of
$G'$. Let $G^\prime= S_{f_1,g_1}\cup S_{f_2,g_2} \cup S_e$ where $f_1\geq g_1, f_2\geq g_2$ and $\min\{f_1,f_2\}>e-1$. By symmetry, we may assume that $g_1\geq g_2$. Let $G^{\prime \prime}$ be obtained from $G^\prime$ by deleting the central edge of $S_{f_1,g_1}$ and joining the centers of $S_e$ and $S_{g_1+1}$. Note that $G^{\prime \prime}=S_{f_2,g_2}\cup S_{g_1,e-1} \cup S_{f_1+1}$. The difference between the number of copies of $3S_a$ in those two graphs is the difference of the number of copies of $3S_a$ that use the central edge of $S_{g_1,e-1}$ and those that use the central edge of $S_{f_1,g_1}$, that is 
$$\left[\binom{f_2+1}{a-1}+\binom{g_2+1}{a-1}\right]\binom{f_1}{a-1}\left[\binom{e-1}{a-2}+\binom{g_1}{a-2}\right]+\binom{f_2}{a-1}\binom{g_2}{a-1}\left[\binom{e-1}{a-2}+\binom{g_1}{a-2}\right]$$
$$-\left[\binom{f_2+1}{a-1}+\binom{g_2+1}{a-1}\right]\binom{e-1}{a-1}\left[\binom{f_1}{a-2}+\binom{g_1}{a-2}\right]-\binom{f_2}{a-1}\binom{g_2}{a-1}\left[\binom{f_1}{a-2}+\binom{g_1}{a-2}\right].$$ We will show that this difference is positive. It is sufficient to show that 
$$\left[\binom{f_2+1}{a-1}+\binom{g_2+1}{a-1}\right]\binom{f_1}{a-1}\binom{g_1}{a-2}+\binom{f_2}{a-1}\binom{g_2}{a-1}\binom{e-1}{a-2}>$$
$$\left[\binom{f_2+1}{a-1}+\binom{g_2+1}{a-1}\right]\binom{e-1}{a-1}\binom{g_1}{a-2}+\binom{f_2}{a-1}\binom{g_2}{a-1}\binom{f_1}{a-2}$$ and 
$$\left[\binom{f_2+1}{a-1}+\binom{g_2+1}{a-1}\right]\binom{f_1}{a-1}\binom{e-1}{a-2}>\left[\binom{f_2+1}{a-1}+\binom{g_2+1}{a-1}\right]\binom{e-1}{a-1}\binom{f_1}{a-2}.$$ 
Equivalently, $$\left[\binom{f_2+1}{a-1}+\binom{g_2+1}{a-1}\right]\binom{g_1}{a-2}\left[\binom{f_1}{a-1}-\binom{e-1}{a-1}\right]>\binom{f_2}{a-1}\binom{g_2}{a-1}\left[\binom{f_1}{a-2}-\binom{e-1}{a-2}\right]$$ and $\binom{f_1}{a-1}\binom{e-1}{a-2}>\binom{e-1}{a-1}\binom{f_1}{a-2}.$
It is enough to show that $$\binom{f_2+1}{a-1}\binom{g_1}{a-2}\left[\binom{f_1}{a-2}\frac{f_1-a+2}{a-1}-\binom{e-1}{a-2}\frac{e-a+1}{a-1}\right]>\binom{f_2}{a-1}\binom{g_2}{a-1}\left[\binom{f_1}{a-2}-\binom{e-1}{a-2}\right]$$ and $\frac{f_1-a+2}{a-1}>\frac{e-a+1}{a-1}.$ Since $f_1>e-1$, the second part is clear and the first part holds if $$ \binom{f_2+1}{a-1}\binom{g_1}{a-2}\frac{f_1-a+2}{a-1}\left[\binom{f_1}{a-2}-\binom{e-1}{a-2}\right]>\binom{f_2}{a-1}\binom{g_2}{a-1}\left[\binom{f_1}{a-2}-\binom{e-1}{a-2}\right].$$ Hence it is sufficient to show that $$\binom{f_2}{a-1}\frac{f_2+1}{f_2-a+2}\binom{g_1}{a-1}\frac{a-1}{g_1-a+2}\cdot\frac{f_1-a+2}{a-1}>\binom{f_2}{a-1}\binom{g_2}{a-1}.$$ It is enough to show that $\binom{f_2}{a-1}\binom{g_1}{a-1}\geq \binom{f_2}{a-1}\binom{g_2}{a-1}$, equivalently, $g_1\geq g_2$. Therefore $N(3S_{a},G^\prime)<N(3S_a,G^{\prime \prime})$. 

Next for the second possibility of $G^\prime$, this case cannot occur, since we construct a $P_5$-free graph $G''$ on $n$
vertices with $N(3S_a,G'')>N(3S_a,G')$, which contradicts the extremality of
$G'$. Let the two double stars be $S_{p_1,q_1}$ and $S_{p_2,q_2}$ where $p_1\geq q_1$ and $ p_2\geq q_2$. From the beginning of the proof, we assume that $q_1,q_2\geq a-1$. Swapping the two double stars if necessary, we may assume that $q_1\geq q_2$. We divide the proof into two cases. 

\textbf{Case 1.} $p_2\geq q_1$. Let $A=S_{p_1,q_1} \cup S_{p_2,q_2}$ and $B=S_{p_1+1,q_1+q_2-1} \cup S_{p_2+2}$. We will show that $N(3S_a,A)<N(3S_a,B)$. 
The difference between the number of copies of $3S_a$ in those two graphs is $\binom{p_1+1}{a-1}\binom{p_2+1}{a-1}\binom{q_1+q_2-1}{a-1}-\binom{p_1}{a-1}\binom{q_1}{a-1}\binom{p_2+1}{a-1}-\binom{p_1}{a-1}\binom{q_1}{a-1}\binom{q_2+1}{a-1}-\binom{p_2}{a-1}\binom{q_2}{a-1}\binom{p_1+1}{a-1}-\binom{p_2}{a-1}\binom{q_2}{a-1}\binom{q_1+1}{a-1}$. We will show that this difference is positive. 

We can compare the product of two binomial coefficients from each term. Since $\binom{p_1+1}{a-1}\binom{p_2+1}{a-1}\geq \max \{\binom{p_1}{a-1}\binom{p_2+1}{a-1},\binom{p_1}{a-1}\binom{q_1}{a-1},\binom{p_2}{a-1}\binom{p_1+1}{a-1},\binom{p_2}{a-1}\binom{q_1+1}{a-1}\}$, it is sufficient to show that $\binom{q_1+q_2-1}{a-1}-\binom{q_1}{a-1}-2\binom{q_2}{a-1}-\binom{q_2+1}{a-1}>0$.

\textbf{Case 2.} $q_1> p_2$. Let $A=S_{p_1,q_1} \cup S_{p_2,q_2}$ and $B=S_{p_1+1,q_1} \cup S_{p_2+q_2+1}$. We will show that $N(3S_a,A)<N(3S_a,B)$.
The difference between the number of copies of $3S_a$ in those two graphs is $\binom{p_1+1}{a-1}\binom{q_1}{a-1}\binom{p_2+q_2}{a-1}-\binom{p_1}{a-1}\binom{q_1}{a-1}\binom{p_2+1}{a-1}-\binom{p_1}{a-1}\binom{q_1}{a-1}\binom{q_2+1}{a-1}-\binom{p_2}{a-1}\binom{q_2}{a-1}\binom{p_1+1}{a-1}-\binom{p_2}{a-1}\binom{q_2}{a-1}\binom{q_1+1}{a-1}$. We will show that this difference is positive. 

Since $\binom{p_1+1}{a-1}\binom{q_1}{a-1}\geq \max \{\binom{p_1}{a-1}\binom{q_1}{a-1},\binom{p_1}{a-1}\binom{q_1}{a-1},\binom{p_2}{a-1}\binom{p_1+1}{a-1},\binom{p_2}{a-1}\binom{q_1+1}{a-1}\}$, it is sufficient to show that $\binom{p_2+q_2}{a-1}-\binom{p_2+1}{a-1}-2\binom{q_2}{a-1}-\binom{q_2+1}{a-1}>0$.

In both cases, it is sufficient to show that $\binom{x+y-1}{a-1}-\binom{x}{a-1}-2\binom{y}{a-1}-\binom{y+1}{a-1}>0$ for $x\geq y\geq a-1 \geq 4$. This can be shown by the following combinatorial proof.

Let $e_1, e_2, \dots, e_{x-2}, f_1, f_2, \dots, f_{y}, f_{y+1}$ be the edges of $S_{x+y}$. We know that $N(S_{a},S_{x+y})=\binom{x+y-1}{a-1}$. On the other hand, we will count $S_a$ in $S_{x+y}$ by dividing into five cases.

\textbf{Case 1.} $E(S_a)\subseteq\{e_1, e_2, \dots, e_{x-2},f_y, f_{y+1}\}$. There are $\binom{x}{a-1}$ sets. Note that this case has at least $(a-1)-2\geq2$ edges of type e.

\textbf{Case 2.} $E(S_a)\subseteq\{f_1, f_2, \dots, f_{y}, f_{y+1}\}$. There are $\binom{y+1}{a-1}$ sets. This case is disjoint from \text{Case 1}.

\textbf{Case 3.} $E(S_a)=\{e_{j_{1}}, f_{j_{2}}, \dots, f_{j_{a-1}}\}$ where $j_{1}< j_{2}< \dots < j_{a-1} \in \{1, 2,\dots, y\}$.
There are $\binom{y}{a-1}$ sets. Since $x\geq y$ and $x-2>j_1$, $e_{j_{1}}$ exists. Since this case has exactly one edge of type e, this case is disjoint from Cases 1 and 2.

\textbf{Case 4.} $E(S_{a})=\{f_{j_{1}}, e_{j_{2}}, f_{j_3},\dots, f_{j_{a-1}}\}$ where $j_{1}< j_{2}< \dots < j_{a-1} \in \{1, 2,\dots, y\}$. 
There are $\binom{y}{a-1}$ sets. Since $j_2<j_3<\dots<j_{a-1}\leq y$, and $x\geq y$, $a\geq 5$, we have $j_2\leq y-
(a-3)\leq x-2$, so $e_{j_2}$ exists. Clearly, this case is disjoint from Cases 1, 2, and 3.

\textbf{Case 5.} The remaining sets. This case is nonempty since it contains $E(S_{a})= \{e_{1}, e_2, f_3, \dots, f_{a-1}\}$, which is not in any of the first four cases.

Hence $\binom{x+y-1}{a-1}-\binom{x}{a-1}-2\binom{y}{a-1}-\binom{y+1}{a-1}>0$ for $x\geq y\geq a-1\geq 4$. So we obtain an extremal graph in the form of a union of a star and a double star. Let $H$ be obtained from this graph by deleting the central edge of the double star. Observe that $H$ is also an extremal graph.

Next, we will show that the components have orders
as equal as possible. Suppose that the components of $H$ are $S_x$, $S_y$ and $S_z$, where $x+1<y$. By Lemma~\ref{lem:1}, we can move a leaf in $S_y$ to $S_x$ to increase the number of $3S_a$ from $ \binom{x-1}{a-1}\binom{y-1}{a-1}\binom{z-1}{a-1}$ to $ \binom{x}{a-1}\binom{y-2}{a-1}\binom{z-1}{a-1}$. That is a contradiction to $N(3S_{a},H)=\ex(n, 3S_{a}, P_{5})$.  Hence the components of $H$ have orders as equal as possible, that is $N(3S_{a},S_3(n))=\ex(n, 3S_{a}, P_{5})$.  
\end{proof}
\section{Proof of Theorem~\ref{thm:2SaP6}}
Let $S_{t_{0},t_{1},\dots ,t_{m}}$ denote the graph obtained from a star with $t_{0}$ edges, a star with $t_{1}$ edges, $\dots$, a star with $t_{m-1}$ edges and a star with $t_{m}$ edges via joining the center of the star with $t_{0}$ edges to each center of the other stars. Note that $S_{t_{0},t_{1},\dots ,t_{m}}$ gives the number of leaves, while $S_a$ gives the number of vertices. We define \emph{a head} to be a vertex of degree at least $a-1$, i.e. it is a center of some $S_a$. 
\begin{proof}[Proof of Theorem~\ref{thm:2SaP6}]
We take an extremal graph $G$ and modify it, without decreasing the number of
copies of $2S_a$, until it becomes $K_{2,n-2}$. Clearly, if $n<2a$ for $a\geq6$, then $\ex(n, 2S_{a}, P_{6})=0=N(2S_{a},K_{2,
n-2})$. So we let $n\geq 2a$ and let $G$ be a $P_6$-free graph on $n$ vertices such that $N(2S_{a},G)=\ex(n, 2S_{a}, P_{6})$ and  there are no edges between two vertices that are not heads in this graph. $G$ exists since edges between two vertices that are not heads are not in any $S_a$. Let $C$ be a component of $G$. Then we divide the proof into three cases, according to the number of heads in $C$. 

\textbf{Case 1.} Component $C$ has at most one head. Then $C$ must be $S_r$ for some $r\geq 1$.

\textbf{Case 2.} Component $C$ has two heads. To maximize the number of $2S_a$, each head must be adjacent to all other vertices in $C$. This does not create $P_6$. Now $C$ becomes the graph obtained from $K_{2,m}$ by adding an edge to the smaller class. Let us denote this graph by $K^\prime_{2,m}$. 

\textbf{Case 3.} Component $C$ has more than two heads. Observe that if there is a path of length at least three between two heads in $C$, then $C$ will have $P_6$ as a subgraph. Indeed, this path has length three or four. If the length is three, we can find a neighbor of each head forming $P_6$ with the path, since each head has degree at least $a-1\geq 5$. If the length is four, we can find a neighbor of one of the heads forming $P_6$ with the path. Let $v_1,v_2,\dots,v_h$ be the heads in $C$. Now, we will divide the proof into two subcases.

\textbf{Case 3.1.} Any two heads in $C$ are not adjacent. Let $V_{ij}=N(v_i)\cap N(v_j)$ for $i<j$. Since a path between $v_i$ and $v_j$ cannot have length one or at least three, we have $V_{ij}\neq \emptyset$. First, we will show that $V_{ij}$ is a singleton. Suppose for the contradiction that there exists $b\neq c$ with $b,c\in V_{ij}$. Let $d\in V_{jk}$ where $k\neq i$. Either $b$ or $c$ is not equal to $d$ say $b\neq d$. Then $v_ibv_jdv_k$ forms a path of length four contradicting the above observation. So we let $V_{ij}=\{v_{ij}\}$ for all $i<j$. Next, we will show that $v_{ij}$ is the same for all $i<j$. Suppose not. Then there exists $i<j<k$ for some $i,j,k$ such that $v_{ij}\neq v_{jk}$, and so $v_iv_{ij}v_jv_{jk}v_k$ forms a path of length four contradicting the above observation. Hence let $v_{ij}=v_0$ for all $i<j$. Observe that non-head other than $v_0$ must have degree one. So we have $C=S_{t_{0},t_{1},\dots,t_{p}}$ where $t_{0}=0$.

\textbf{Case 3.2.} There exist two heads that are adjacent, say $v_1$ and $v_2$. Next, considering another head $v_3$, this head must be adjacent to $v_1$ or $v_2$. Suppose not. Since a path between $v_2$ and $v_3$ cannot have length one or at least three, there is a path of length two between $v_2$ and $v_3$. Therefore this path together with $v_1v_2$ form a path of length three between $v_1$ and $v_3$, a contradiction. 

\textbf{Case 3.2.1} $v_3$ is adjacent to both $v_1$ and $v_2$. Observe that there are exactly three heads in $C$. Suppose not. There exists another head $v_4$. Since $C$ is connected, there exists a path between $v_4$ and one of $v_1,v_2$ or $v_3$. Then this path together with triangle $v_1v_2v_3$ contains a path of length at least three between two heads. Observe that every non-head is a neighbor of exactly one of $v_1, v_2, v_3$ otherwise there is a path of length three between two heads. Now $C$ becomes the graph obtained from three stars with $t_0$ edges, $t_1$ edges and $t_2$ edges by joining every pair of their centers. Let us denote this graph by $S^*_{t_0,t_1,t_2}$.

\textbf{Case 3.2.2} $v_3$ is adjacent to exactly one of $v_1$ and $v_2$. Without loss of generality, $v_3$ is adjacent to $v_1$ but not adjacent to $v_2$. Suppose that there are more than three heads in $C$. Consider each head $v_i$ other than $v_1,v_2,v_3$. Since $C$ is connected, there exists a path between $v_i$ and one of $v_1,v_2,v_3$. If this path has a length of at least two, then this path together with the path $v_2v_1v_3$ contains a path of length three between two heads. Hence this path has length one. That means $v_i$  must be adjacent to $v_1,v_2$ or $v_3$. Clearly, $v_i$ must be adjacent to only $v_1$. Observe that $v_j$ and $v_k$ are not adjacent for all $j\neq k$, and $j,k>1$, otherwise we would be in Case 3.2.1. Let $V_{ij}=N(v_i)\cap N(v_j)$ where $v_i$ and $v_j$ are heads. Then $V_{1j}=\emptyset$ for $j>1$. Indeed, suppose $u\in V_{1j}$. Then $v_juv_1v_k$ forms a path of length three between $v_j$ and $v_k$, a contradiction. Observe that $V_{ij}=\{v_1\}$ for all $i\neq j$, and $i,j>1$. Indeed, suppose $u\in V_{ij}$ and $u\neq v_1$. Then $v_iuv_jv_1$ forms a path of length three between $v_i$ and $v_1$, a contradiction. We can conclude that every non-head must have degree one. So we have $C=S_{t_{0},t_{1},\dots,t_{p}}$ for $p\geq 2$.  

Hence, from all three cases, each component of $G$ is either of the form $S_r$, $K^\prime_{2,m}$, $S_{t_{0},t_{1},\dots,t_{p}}$ where $p\geq2$,  or $S^*_{t_0,t_1,t_2}$.

Next, we will show that we can find an extremal graph where each component is of the form $K^\prime_{2,m}$. We can modify any graph $A$ without decreasing the number of copies of $2S_a$ by the following five methods.

1. If $A$ has two stars as components, we can replace those two stars $S_{r_1}$ and $S_{r_2}$ by $K^\prime_{2,r_1+r_2-2}$.

2. If $A$ contains $S_{t_{0},t_{1},\dots,t_{p}}$ where $p\geq3$ as a component, we can replace it by $S_{w_0,w_1,w_2}$ with the same number of vertices.

3. If $A$ contains $S_{t_0,t_1,t_2}$ as a component, we can add an edge to make it $S^*_{t_0,t_1,t_2}$. 

4. If $A$ contains $S^*_{x,y,z}$ as a component, we can replace it by $K^\prime_{2,x+y+z+1}$.

5. If $A$ contains a star $S_{r}$ and $K^\prime_{2,m}$ as components, we can replace those by $K^\prime_{2,m+r}$.

Clearly, the first and third methods do not decrease the number of $2S_a$. Lemmas~\ref{lem:5}, \ref{lem:6}, and \ref{lem:7} will show that the same holds for the second, fourth, and fifth methods respectively. We apply these five methods to $G$ repeatedly to get an extremal graph until it is not possible. The process terminates. Give a component weight $3$ if it is $S_{t_0,t_1,
\dots,t_p}$ with $p\geq 3$, weight $2$ if it is $S_{t_0,t_1,t_2}$, weight $1$ if
it is a star or $S^*_{t_0,t_1,t_2}$, and weight $0$ if it is $K^\prime_{2,m}$.
Each of methods 1 to 5 decreases the total weight, which is a nonnegative integer. We claim that each component of the final extremal graph $G^\prime$ is of the form $K^\prime_{2,m}$. Indeed, if $G^\prime$ contains $S_{t_{0},t_{1},\dots,t_{p}}$ where $p\geq3$, $S_{t_0,t_1,t_2}$, or $S^*_{t_1,t_2,t_3}$ as a component, we can apply methods 2, 3, and 4 respectively. If $G^\prime$ has more than one star component, we can apply method 1. Hence $G^\prime$ has at most one star. If $G^\prime$ has a star and $K^\prime_{2,m}$ as components, we can apply method 5. Note that $G^\prime$ cannot be a star, since the number of $2S_{a}$ in a star is zero. So each component of $G^\prime$ is of the form $K^\prime_{2,m}$.

Next, we will prove that method 2 does not decrease the number of $2S_a$ by using the next lemma repeatedly. This lemma allows us to modify any component of the form $S_{t_{0},t_{1},\dots,t_{m-1},t_{m}}$ where $m\geq3$ to a component of the same form with one fewer head.

\begin{lemma}\label{lem:5}
Let $A$ be a graph containing $S_{t_{0},t_{1},\dots,t_{m-1},t_{m}}$ as a component where $t_{1} \geq t_{2} \geq \dots \geq t_{m-1} \geq t_{m}$ and $m\geq 3$. Let $B$ be obtained from $A$ by replacing that component with $S_{t_{0}+1,t_{1},\dots,t_{m-1}+t_{m}}$. Then $N(2S_{a},A)\leq N(2S_{a},B)$.     
\end{lemma} 
\begin{proof}
Let $A=A_1\cup A_2$ and $B=B_1\cup B_2$ where $A_1=B_1, A_2=S_{t_{0},t_{1},\dots,t_{m-1},t_{m}}$ and $B_2=S_{t_{0}+1,t_{1},\dots,t_{m-1}+t_{m}}$. It is enough to show that $$N(S_{a}, A_2)\leq N(S_{a},B_2) \text{ and } N(2S_{a}, A_2)\leq N(2S_{a}, B_2).$$

Let $v_0, v_1,\dots,v_m$ be the centers of the stars with $t_0,t_1,\dots,t_m$ leaves in $A_2$ respectively, and let $e_1,e_2,\dots,e_{t_{m-2}},f_1,f_2,\dots,f_{t_{m-1}},g_1,g_2,\dots,g_{t_m}$ be the edges of the stars with $t_{m-2},t_{m-1}$ and $t_m$ leaves in $A_2$ respectively. There are natural bijections between $V(A_2)$ and $V(B_2)$ and between $E(A_2)$ and $E(B_2)$ since we obtain $B_2$ from $A_2$ by moving all leaves of the center with $t_m$ leaves to the center with $t_{m-1}$ leaves. Then we can write $v^\prime_i,e^\prime_i,f^\prime_i,g^\prime_i$ for the images of $v_i,e_i,f_i,g_i$ under this map respectively. 

The first part is clear since we can send all edges of $S_a$ under the natural map except if the center of $S_a$ is $v_m$, then we send $v_0v_m$ to $v^\prime_0v^\prime_{m-1}$. We prove the second part by constructing an injection from $\mathcal{N}(2S_{a},A_2)$ to $\mathcal{N}(2S_{a},B_2)$.

If the two stars of the copy of
$2S_a$ have centers in $\{v_0,v_1,\dots,v_{m-1}\}$, we send it to $B$ naturally. If the first $S_a$ has center in $\{v_0,v_1,\dots,v_{m-2}\}$ and does not contain $v_0v_{m-1}$ and the second $S_a$ has center $v_m$, we send the first $S_a$ naturally and send the other $$S_a(g_{i_1},g_{i_2},\dots,g_{i_{a-1}}/v_0v_m) \text{ to } S_a(g^\prime_{i_1},g^\prime_{i_2},\dots,g^\prime_{i_{a-1}}/v^\prime_0v^\prime_{m-1}).$$ If the first $S_a$ has center $v_0$ and contains $v_0v_{m-1}$, we send this edge
to $v^\prime_0v^\prime_m$ instead.

If the first $S_a$ has center $v_{m-1}$ and the second $S_a$ has center $v_m$, we send the first $$S_a(f_{i_1},f_{i_2},\dots,f_{i_{a-1}}/v_0v_{m-1}) \text{ to }S_a(e^\prime_{i_1},e^\prime_{i_2},\dots,e^\prime_{i_{a-1}}/v^\prime_0v^\prime_{m-2})$$ and send the other $S_a(g_{i_1},g_{i_2},\dots,g_{i_{a-1}}/v_0v_m) \text{ to } S_a(f^\prime_{i_1},g^\prime_{i_2},\dots,g^\prime_{i_{a-1}}/v^\prime_0v^\prime_{m-1}).$

Hence we get $N(2S_{a},A)\leq N(2S_{a},B)$.
\end{proof} 
Next, we will prove that method 4 does not decrease the number of $2S_a$ in the next lemma. This lemma allows us to replace any component of the form $S^*_{x,y,z}$ with $K^\prime_{2,x+y+z+1}$.
\begin{lemma}\label{lem:6}
Let $A$ be a graph containing $S^*_{x,y,z}$ as a component. Let $B$ be obtained from $A$ by replacing that component with $K^\prime_{2,x+y+z+1}$. Then $N(2S_{a},A)\leq N(2S_{a},B)$.
\end{lemma}
\begin{proof}
Let $A=A_1\cup A_2$ and $B=B_1\cup B_2$ where $A_1=B_1, A_2=S^*_{x,y,z}$ and $B_2=K^\prime_{2,x+y+z+1}$. It is enough to show that $N(S_{a},A_2)\leq N(S_{a},B_2)$ and $N(2S_{a},A_2)\leq N(2S_{a},B_2).$ Let $X, Y$ and $Z$ be the three centers and let $e_1, e_2, \dots, e_{x}, f_1, f_2, \dots, f_{y}, g_1,g_2, \dots, g_{z},XY,YZ,ZX$ be the edges of $A_2$ where $e_i,f_i,g_i$ are the edges incident to $X,Y,Z$ respectively. 
Let $W_1$ and $W_2$ be the two points in the smaller part of $B_2$, let $e^\prime_1, e^\prime_2, \dots, e^\prime_{x}, f^\prime_1, f^\prime_2, \dots,f^\prime_{y}, g^\prime_1,g^\prime_2, \dots, g^\prime_{z},W_1W_2,h^\prime$ be the edges in $B_2$ incident to $W_1$ and let $e^{\prime\prime}_1, e^{\prime\prime}_2, \dots, e^{\prime\prime}_{x}, f^{\prime\prime}_1, f^{\prime\prime}_2, \dots, f^{\prime\prime}_{y}, g^{\prime\prime}_1, g^{\prime\prime}_2, \dots,g^{\prime\prime}_{z},W_1W_2,h^{\prime\prime}$ be the edges in $K^\prime_{2,x+y+z+1}$ incident to $W_2$. 

We prove the first part by constructing an injection from $\mathcal{N}(S_{a},A_2)$ to $\mathcal{N}(S_{a},B_2)$. This can be done by sending 
$$S_a(d_{i_1},d_{i_2},\dots,d_{i_{a-2}},d_{i_{a-1}}) \text{ to } S_a(d^\prime_{i_1},d^\prime_{i_2},\dots,d^\prime_{i_{a-2}},d^\prime_{i_{a-1}}),$$$$S_a(e_{i_1},e_{i_2},\dots,e_{i_{a-2}},XY/ZX) \text{ to } S_a(e^\prime_{i_1},e^\prime_{i_2},\dots,e^\prime_{i_{a-2}},W_1W_2/h^\prime),$$$$S_a(f_{i_1},f_{i_2},\dots,f_{i_{a-2}},XY/YZ) \text{ to } S_a(f^\prime_{i_1},f^\prime_{i_2},\dots,f^\prime_{i_{a-2}},W_1W_2/h^\prime),$$$$S_a(g_{i_1},g_{i_2},\dots,g_{i_{a-2}},YZ/ZX) \text{ to } S_a(g^\prime_{i_1},g^\prime_{i_2},\dots,g^\prime_{i_{a-2}},W_1W_2/h^\prime),$$
$$S_a(d_{i_1},d_{i_2},\dots,d_{i_{a-3}},\{XY,YZ,ZX\},\{XY,YZ,ZX\}) \text{ to } S_a(d^\prime_{i_1},d^\prime_{i_2},\dots,d^\prime_{i_{a-3}},W_1W_2,h^\prime)$$ where $d=e,f,g$,
and we write the edges of $S_a$ in the following order: $$e_1, e_2, \dots, e_{x}, f_1, f_2, \dots, f_{y}, g_1,g_2, \dots, g_{z},XY,YZ,ZX.$$ 
We prove the second part by constructing an injection from $\mathcal{N}(2S_{a},A_2)$ to $\mathcal{N}(2S_{a},B_2)$. Note that $2S_a$ can use only one of $\{XY, YZ, ZX\}$. Assume the first $S_a$ does not use $XY,YZ$ and $ZX$. If neither star uses $XY$, $YZ$ or $ZX$, then the first star is the one whose
edges come first in the order $e$, $f$, $g$. 
We send the first $S_a(d_{i_1},d_{i_2},\dots,d_{i_{a-1}})$ to $S_a(d^\prime_{i_1},d^\prime_{i_2},\dots,d^\prime_{i_{a-1}})$ where $d=e,f,g$, and send the second $S_a(d_{i_1},d_{i_2},\dots,d_{i_{a-2}},d_{i_{a-1}}/\{XY,YZ,ZX\})$ to $S_a(d^{\prime\prime}_{i_1},d^{\prime\prime}_{i_2},\dots,d^{\prime\prime}_{i_{a-2}},d^{\prime\prime}_{i_{a-1}}/h^{\prime\prime})$ where $d=e,f,g$. 

Hence we get $N(2S_{a},A)\leq N(2S_{a},B)$.
\end{proof}
Next, we prove that method 5 does not decrease the number of $2S_a$ in the next lemma. This lemma allows us to replace any components of the forms $S_r\cup K^\prime_{2,m}$ with $K^\prime_{2,m+r}$.
\begin{lemma}\label{lem:7}
Let $A$ be a graph containing $S_r$ and $K^\prime_{2,m}$ as components. Let $B$ be obtained from $A$ by replacing those two components with $K^\prime_{2,m+r}$. Then $N(2S_{a},A)\leq N(2S_{a},B)$.
\end{lemma}
\begin{proof}
Let $A=A_1\cup A_2$ and $B=B_1\cup B_2$ where $A_1=B_1, A_2=S_r \cup K^\prime_{2,m}$ and $B_2=K^\prime_{2,m+r}$. It is enough to show that $N(S_{a},A_2)\leq N(S_{a},B_2)$ and $N(2S_{a},A_2)\leq N(2S_{a},B_2).$ 

Let $e_1, e_2, \dots,e_{r-1}$ be the edges of $S_r$, and let $W_1$ and $W_2$ be the two vertices in the smaller part of $K^\prime_{2,m}$. Let $f_1, f_2, \dots, f_{m}, g_1, g_2, \dots, g_{m},W_1W_2$ be the edges in $K^\prime_{2,m}$ where $f_i$ are the edges incident to $W_1$ and $g_i$ are the edges incident to $W_2$. Let $W^\prime_1$ and $W^\prime_2$ be the two vertices in the smaller part of $K^\prime_{2,m+r}$, let $f^{\prime}_1, f^{\prime}_2, \dots, f^{\prime}_{m+r}, g^{\prime}_1, g^{\prime}_2, \dots, g^{\prime}_{m+r}, W^\prime_1W^\prime_2$ be the edges in $K^\prime_{2,m+r}$ where $f^\prime_i$ are the edges incident to $W^\prime_1$ and $g^\prime_i$ are the edges incident to $W^\prime_2$.

The first part is done by sending $S_a(e_{i_1},e_{i_2},\dots,e_{i_{a-1}})$ to $S_a(f^\prime_{m+i_1},f^\prime_{m+i_2}, \dots,f^\prime_{m+i_{a-1}})$, and sending  $S_a(d_{i_1},d_{i_2},\dots,d_{i_{a-1}}/W_1W_2) \text{ to } S_a(d^\prime_{i_1},d^\prime_{i_2},\dots,d^\prime_{i_{a-1}}/d^\prime_{m+r})$ where $d=f,g$. We prove the second part by constructing an injection from $\mathcal{N}(2S_{a},A_2)$ to $\mathcal{N}(2S_{a},B_2)$.

If the first $S_a$ is from the component $S_r$ and the other $S_a$ has center $W_1$, we send the first $S_a(e_{i_1},e_{i_2},\dots,e_{i_{a-1}})$ to $S_a(g^\prime_{m+i_1},g^\prime_{m+i_2}, \dots,g^\prime_{m+i_{a-1}})$ and send the second $$S_a(f_{i_1},f_{i_2},\dots,f_{i_{a-1}}/W_1W_2) \text{ to } S_a(f^\prime_{i_1},f^\prime_{i_2},\dots,f^\prime_{i_{a-1}}/f^\prime_{m+r}).$$

If the first $S_a$ is from the component $S_r$ and the other $S_a$ has center $W_2$, we send similarly to the previous case.

 If the two stars of the copy of
$2S_a$ have centers $W_1$ and $W_2$, we send the first $S_a(f_{i_1},f_{i_2},\dots,f_{i_{a-1}})$ to $S_a(f^\prime_{i_1},f^\prime_{i_2},\dots,f^\prime_{i_{a-1}})$ and send the second $S_a(g_{i_1},g_{i_2},\dots,g_{i_{a-1}})$ to $S_a(g^\prime_{i_1},g^\prime_{i_2},\dots,g^\prime_{i_{a-1}})$.

Hence we get $N(2S_{a},A)\leq N(2S_{a},B)$.
\end{proof}
By the five methods above, each component of the final extremal graph $G^\prime$ is of the form $K^\prime_{2,m}$. Next we will combine all components of the form $K^\prime_{2,m}$ into one component by the next lemma. The following lemma allows us to replace any components of the form $K^\prime_{2,p}\cup K^\prime_{2,q}$ with $K^\prime_{2,p+q+2}$.
\begin{lemma}\label{lem:8}
Let $A$ be a graph containing $K^\prime_{2,p}$ and $K^\prime_{2,q}$ as components. Let $B$ be obtained from $A$ by replacing those two components with $K^\prime_{2,p+q+2}$. Then $N(2S_a,A)\leq N(2S_a,B)$.   
\end{lemma}
\begin{proof}
Let $A=A_1\cup A_2$ and $B=B_1\cup B_2$ where $A_1=B_1, A_2=K^\prime_{2,p}\cup K^\prime_{2,q}$ and $B_2=K^\prime_{2,p+q+2}$. It is enough to show that $N(S_{a},A_2)\leq N(S_{a},B_2)$ and $N(2S_{a},A_2)\leq N(2S_{a},B_2).$ 

Let $W_1$ and $W_2$ be the two vertices in smaller part of $K^\prime_{2,p}$ in $A$, let $W_3$ and $W_4$ be the two vertices in smaller part of $K^\prime_{2,q}$ in $A$, and let $W_5$ and $W_6$ be the two vertices in smaller part of $B_2$. Let $e_1, e_2, \dots, e_{p}, f_1, f_2, \dots, f_{p}, W_1W_2$ be the edges of $K^\prime_{2,p}$ in $A$ where $e_i$ are the edges incident to $W_1$, and $f_i$ are the edges incident to $W_2$, and let $g_1, g_2, \dots, g_{q}, h_1, h_2, \dots, h_{q},W_3W_4$ be the edges of $K^\prime_{2,q}$ in $A$ where $g_j$ are the edges incident to $W_3$, and $h_j$ are the edges incident to $W_4$. Let $$e^\prime_1, e^\prime_2, \dots, e^\prime_{p}, e^\prime_{p+1}, f^\prime_1,f^\prime_2, \dots, f^\prime_{p}, f^\prime_{p+1}, g^\prime_1, g^\prime_2, \dots, g^\prime_{q}, g^\prime_{q+1}, h^\prime_1, h^\prime_2, \dots, h^\prime_{q},h^\prime_{q+1},W_5W_6$$ be the edges of $B_2$ where $e^\prime_i$ and $g^\prime_j$ are the edges incident to $W_5$, and $f^\prime_i$ and $h^\prime_j$ are the edges incident to $W_6$. 

The first part is done by injection $\phi_1\colon \mathcal{N}(S_{a}, A_2)\rightarrow \mathcal{N}(S_{a}, B_2)$ which sends $S_{a}(d_{i_1}, d_{i_2}, \dots, d_{i_{a-1}})$ to $S_{a}(d^\prime_{i_{1}},d^\prime_{i_{2}}, \dots, d^\prime_{i_{a-1}})$ where $d=e,f,g,h$, sends $S_{a}(e_{i_1}, e_{i_2}, \dots, e_{i_{a-2}},W_1W_2)$ to $S_{a}(e^\prime_{i_1},e^\prime_{i_2}, \dots, e^\prime_{i_{a-2}},e^\prime_{p+1})$, sends $S_{a}(f_{i_1}, f_{i_2}, \dots, f_{i_{a-2}},W_1W_2)$ to $S_{a}(f^\prime_{i_{1}},f^\prime_{i_2}, \dots, f^\prime_{i_{a-2}},f^\prime_{p+1})$, sends $S_{a}(g_{i_1}, g_{i_2}, \dots, g_{i_{a-2}},W_3W_4)$ to $S_{a}(g^\prime_{i_1},g^\prime_{i_2}, \dots, g^\prime_{i_{a-2}},g^\prime_{q+1})$ and sends $$S_{a}(h_{i_1}, h_{i_2}, \dots, h_{i_{a-2}},W_3W_4) \text{ to } S_{a}(h^\prime_{i_1},h^\prime_{i_2}, \dots, h^\prime_{i_{a-2}},h^\prime_{q+1}).$$ 

We prove the second part by constructing an injection from $\mathcal{N}(2S_{a}, A_2)$ to $\mathcal{N}(2S_{a},B_2)$. 

If the two stars of the copy of
$2S_a$ have centers $W_i$ and $W_j$ where $i\in\{1,3\}$ and $j\in\{2,4\}$, we send it by $\phi_1\times\phi_1$.

If the two stars of the copy of
$2S_a$ have centers $W_1$ and $W_3$, we send $S_{a}(e_{i_{1}}, e_{i_{2}}, \dots, e_{i_{a-1}}/W_1W_2) \cup S_{a}(g_{j_{1}}, g_{j_{2}}, \dots, g_{j_{a-1}}/W_3W_4)$ where $i_{1}< i_{2}< \dots< i_{a-1} \in \{1, 2,\dots, p\}$ and $j_{1}< j_{2}<\dots< j_{a-1} \in \{1, 2,\dots, q\}$ to $S_{a}(g^\prime_{j_{1}}, e^\prime_{i_{2}}, e^\prime_{i_{3}}, \dots, e^\prime_{i_{a-1}}/e^\prime_{p+1}) \cup S_{a}(f^\prime_{i_{1}}, h^\prime_{j_{2}}, h^\prime_{j_{3}}, \dots, h^\prime_{j_{a-1}}/h^\prime_{q+1})$.

 If the two stars of the copy of
$2S_a$ have centers $W_2$ and $W_4$, we send $S_{a}(f_{i_{1}}, f_{i_{2}}, \dots, f_{i_{a-1}}/W_1W_2) \cup S_{a}(h_{j_{1}}, h_{j_{2}}, \dots, h_{j_{a-1}}/W_3W_4)$ where $i_{1}< i_{2}< \dots< i_{a-1} \in \{1, 2,\dots, p\}$ and $j_{1}< j_{2}< \dots < j_{a-1} \in \{1, 2,\dots, q\}$ to $S_{a}(h^\prime_{j_{1}}, f^\prime_{i_{2}}, f^\prime_{i_{3}}, \dots, f^\prime_{i_{a-1}}/f^\prime_{p+1}) \cup S_{a}(e^\prime_{i_{1}}, g^\prime_{j_{2}}, g^\prime_{j_{3}}, \dots, g^\prime_{j_{a-1}}/g^\prime_{q+1})$.

Hence we get $N(2S_{a},A)\leq N(2S_{a},B)$.  
\end{proof}
We use the above lemma repeatedly to have an extremal graph $G^{\prime\prime}=K^\prime_{2,n-2}$. Since $N(2S_{a},K_{2,n-2})=N(2S_{a},K^\prime_{2,n-2})$ as the edge between the two vertices in the smaller part cannot be used in $2S_a$, we can assume that $G^{\prime\prime}=K_{2,n-2}$. Then we have $N(2S_{a},K_{2,n-2})=\ex(n, 2S_{a}, P_{6})$.
\end{proof}
\section{Proof of Theorem~\ref{thm:lSaMl}}
\begin{proof}[Proof of Theorem~\ref{thm:lSaMl}] Let $G$ be an $M_{l+1}$-free graph on $n$ vertices such that $N(lS_{a},G)=\ex(n, lS_{a}, M_{l+1})$. We will show that the set of centers of any $lS_a$ in $G$ is unique. Suppose not. Let $G_1$ and $G_2$ be two $lS_a$ with different sets of centers, say $\{u_1, u_2, \dots, u_l\}$ and $\{v_1, v_2, \dots, v_l\}$ respectively. Without loss of generality, $u_i\ne v_j$ for all $1\leq i, j \leq k$ and $u_t= v_t$ for all $t > k$. In particular, $v_i\notin \{u_1, u_2, \dots, u_l\}$ for all $1\leq i \leq k$. We consider a leaf $w$ of the $S_a$ with center $v_i$ in $G_2$. Then $w\in \{u_1, u_2, \dots, u_l\}$, otherwise it will force $M_{l+1}$ to appear. Indeed, this matching consists of an edge $v_iw$ and other $l$ edges, one from each $S_a$ in $G_1$ that are not incident to $v_i$ and $w$. Note that this is possible because $a\geq4$. Moreover, $w\notin \{u_{k+1}, u_{k+2}, \dots, u_l\}$ because $u_t= v_t$ for all $t>k$. Hence, $w\in \{u_1, u_2, \dots, u_k\}$. Since $w$ is arbitrary, the leaves of $kS_a$ with centers $v_1,v_2,\dots,v_k$ in $G_2$ must be in $\{u_1, u_2, \dots, u_k\}$ which is a contradiction, as there are $k(a-1)>k$ such leaves. 

We have that the set of centers of any $lS_a$ is unique, say $\{u_1, u_2, \dots, u_l\}$. Deleting all edges between two vertices outside and between two vertices inside $\{u_1, u_2, \dots, u_l\}$ preserves the number of $lS_a$ since those edges cannot be in any $lS_a$. Now $G\subseteq K_{l,n-l}$ and $K_{l,n-l}$ contains no $M_{l+1}$, so $
\ex(n,lS_a,M_{l+1})=N(lS_a,G)\leq N(lS_a,K_{l,n-l})\leq\ex(n,lS_a,M_{l+1})$. Then we have $\ex(n, lS_{a}, M_{l+1})=N(lS_{a},K_{l,n-l})$.
\end{proof}
\section{Conclusion}
\label{sec:conclude}
The condition $a\geq 5$ in Theorem~\ref{thm:lSaP5} cannot be dropped.
Indeed, when $a=4$ and $8\leq n\leq 13$, the graph $K_4\cup S_{n-4}$
contains more copies of $2S_4$ than $S_2(n)$. A similar but longer case
analysis, in which components isomorphic to $K_4$ must be kept, shows that
$S_2(n)$ is again extremal for $n\geq 14$; we omit the details.

In the future, one can study $\ex(n,lS_a,P_4)$ for $l\geq 2^{a-1}$. As $n\to\infty$, the ratio of $N(lS_a,S_{l+1}(n))$ to $N(lS_a,S_l(n))$ tends
to $(l+1)\left(\frac{l}{l+1}\right)^{(a-1)l}$, which is greater than $1$
when $a=4$ and $l\geq 18$. What is the largest $l$ for which $S_l(n)$ is
extremal for all large $n$? Determine $\ex(n,2S_a,P_k)$ for $k\geq 7$ and $a$ large.
\section*{Declaration of generative AI and AI-assisted technologies in the
manuscript preparation process}
During the preparation of this work, the authors used Claude (Anthropic) for
proofreading and checking the proofs. After using this tool, the authors reviewed
and edited the content as needed and take full responsibility for the content of
the published article.
\bibliographystyle{siam}
\bibliography{partsat}

\begin{thebibliography}{10}

\bibitem{MR3548290}
{\sc N.~Alon and C.~Shikhelman}, {\em Many {$T$} copies in {$H$}-free graphs}, J. Combin. Theory Ser. B, 121 (2016), pp.~146--172.

\bibitem{MR4557787}
{\sc D.~Gerbner}, {\em Generalized {T}ur\'{a}n problems for double stars}, Discrete Math., 346 (2023), pp.~Paper No. 113395, 9.

\bibitem{MR4535713}
\leavevmode\vrule height 2pt depth -1.6pt width 23pt, {\em Generalized {T}ur\'{a}n problems for small graphs}, Discuss. Math. Graph Theory, 43 (2023), pp.~549--572.

\bibitem{MR4728571}
\leavevmode\vrule height 2pt depth -1.6pt width 23pt, {\em Generalized {T}ur\'{a}n results for disjoint cliques}, Discrete Math., 347 (2024), pp.~Paper No. 114024, 6.

\bibitem{Gerbner2024}
\leavevmode\vrule height 2pt depth -1.6pt width 23pt, {\em Generalized {T}ur\'{a}n results for matchings}, Discrete Math. Lett., 14 (2024), pp.~44--49.

\bibitem{MR3996750}
{\sc D.~Gerbner, A.~Methuku, and M.~Vizer}, {\em Generalized {T}ur\'{a}n problems for disjoint copies of graphs}, Discrete Math., 342 (2019), pp.~3130--3141.

\bibitem{Gyori}
{\sc E.~Gy\H{o}ri, N.~Salia, C.~Tompkins, and O.~Zamora}, {\em The maximum number of {$P_\ell$} copies in {$P_k$}-free graphs}, Discrete Math. Theor. Comput. Sci., 21 (2019), p.~Paper No. 14.

\bibitem{MR4578297}
{\sc E.~Gy\H{o}ri, R.~Wang, and S.~Woolfson}, {\em Extremal problems of double stars}, Discrete Math. Theor. Comput. Sci., 24 (2022), pp.~Paper No. 4, 18.

\bibitem{Huang}
{\sc S.~Huang and J.~Qian}, {\em The maximum number of stars in a graph without linear forest}, Graphs and Combinatorics, 38 (2022), p.~Paper No. 173.

\bibitem{Letzter}
{\sc S.~Letzter}, {\em Many {$H$}-copies in graphs with a forbidden tree}, SIAM J. Discrete Math., 33 (2019), pp.~2360--2368.

\bibitem{Liu}
{\sc Y.~Liu and L.~Zhang}, {\em The maximum number of complete multipartite subgraphs in graphs with given circumference or matching number}, Discrete Mathematics, 347 (2024), p.~Paper No. 113734.

\bibitem{MR18405}
{\sc P.~Tur\'{a}n}, {\em Eine {E}xtremalaufgabe aus der {G}raphentheorie}, Mat. Fiz. Lapok, 48 (1941), pp.~436--452.

\bibitem{MR4452851}
{\sc X.~Yuan and W.~Yang}, {\em On generalized {T}ur\'{a}n number of two disjoint cliques}, Graphs Combin., 38 (2022), pp.~Paper No. 116, 9.

\bibitem{MR4430071}
{\sc X.~Zhu and Y.~Chen}, {\em Generalized {T}ur\'{a}n number for linear forests}, Discrete Math., 345 (2022), pp.~Paper No. 112997, 12.

\end{thebibliography}
\end{document}